\documentclass[11pt,letterpaper]{article}
\usepackage{mathtools,amssymb}
\usepackage[margin=1in]{geometry}
\usepackage{parskip}
\usepackage{microtype}
\usepackage{xcolor}
\usepackage{tikz}
\usetikzlibrary{arrows.meta}
\usepackage{amsthm}
\usepackage{aliascnt}
\usepackage{hyperref}
\usepackage[capitalise,nameinlink,noabbrev]{cleveref}

\definecolor{LinkBlue}{HTML}{2B5483}
\hypersetup{colorlinks=true,allcolors=LinkBlue,bookmarksnumbered=true}
\numberwithin{equation}{section}

\theoremstyle{plain}
\newtheorem{theorem}{Theorem}[section]
\newaliascnt{lemma}{theorem}
\newtheorem{lemma}[lemma]{Lemma}
\aliascntresetthe{lemma}
\crefname{theorem}{Theorem}{Theorems}
\Crefname{theorem}{Theorem}{Theorems}
\crefname{lemma}{Lemma}{Lemmas}
\Crefname{lemma}{Lemma}{Lemmas}

\newcommand{\N}{\mathbb{N}}
\newcommand{\Z}{\mathbb{Z}}
\newcommand{\R}{\mathbb{R}}
\DeclareMathOperator{\conv}{conv}
\DeclareMathOperator{\cone}{cone}
\newcommand{\cpol}{\mathfrak{c}^{\mathrm{pol}}}
\newcommand{\ccone}{\mathfrak{c}^{\mathrm{cone}}}
\newcommand{\Orth}[1]{\R_{\ge0}^{#1}}
\newcommand{\pr}{\pi}

\newcommand{\affiliation}[1]{\def\paperaffiliation{#1}}
\newcommand{\emails}[1]{\def\paperemails{#1}}
\newcommand{\emailaddress}[1]{\href{mailto:#1}{\nolinkurl{#1}}}
\date{}
\makeatletter
\renewcommand{\@maketitle}{%
  \newpage
  \null
  \vskip 2em
  \begin{center}%
    \setlength{\parskip}{0pt}%
    \let\footnote\thanks
    {\LARGE\@title\par}%
    \vskip 1.5em
    {\large\lineskip .5em\begin{tabular}[t]{c}\@author\end{tabular}\par}%
    \vskip .75em
    {\small\paperaffiliation\par}%
    \vskip .25em
    {\small\paperemails\par}%
  \end{center}%
  \par\vskip 1.5em
}
\makeatother

\title{Linear Bounds for Unimodular Covers}
\author{Timm Oertel \and Nicola Wengiel}
\affiliation{Department of Mathematics, FAU Erlangen-N\"urnberg}
\emails{\emailaddress{timm.oertel@fau.de}\quad\emailaddress{nicola.wengiel@fau.de}}
\hypersetup{pdftitle={Linear Bounds for Unimodular Covers},pdfauthor={Timm Oertel, Nicola Wengiel}}

\begin{document}
\maketitle
\begin{abstract}
We show that $kP$ has a unimodular cover for every lattice $d$-polytope $P$ and every integer $k\ge2d$. The same bound holds for covers of rational pointed $d$-cones by unimodular cones, where the size of the generators takes the role of $k$. The previous upper bounds, due to Bruns, Gubeladze, and von Thaden, were $O(d^{7.38})$ for polytopes and $O(d^{5.88})$ for cones. In view of the known lower bound $d-1$, these bounds are optimal up to a constant factor.
\end{abstract}

\section{Introduction}
\label{sec:Introduction}

A \emph{lattice polytope} is a polytope with vertices in $\Z^d$, and a lattice $d$-simplex in $\R^d$ is \emph{unimodular} if its edge vectors at one vertex form a basis of $\Z^d$. We say that a lattice $d$-polytope $P$ has a \emph{unimodular cover} if it is a union of unimodular $d$-simplices. Every lattice polytope with a unimodular triangulation has a unimodular cover, and every lattice polytope with a unimodular cover is normal, that is, it has the integer decomposition property. However, not every normal lattice polytope has a unimodular cover~\cite{BrunsGubeladze99}. These properties arise in toric geometry, commutative algebra, and integer programming; see~\cite[Chapters~2 and~3]{BrunsGubeladze09} and~\cite[Section~1.2]{HPPS21}.

The covering properties improve under dilation. Knudsen, Mumford, and Waterman~\cite[Chapter~III]{KKMS73} proved that every lattice polytope $P$ has a dilation $kP$ with a unimodular triangulation, and Liu~\cite[Theorem~1.2]{Liu21} showed that this holds for every sufficiently large integer $k$. In both results the dilation factor depends on $P$. For unimodular covers, Bruns, Gubeladze, and Trung~\cite[Theorem~1.3.1]{BGT97} proved that $kP$ has a unimodular cover for all sufficiently large $k$, and Bruns and Gubeladze~\cite{BrunsGubeladze02} showed that the threshold can be chosen depending only on the dimension. Following~\cite{BrunsGubeladze02}, let $\cpol_d$ be the smallest positive integer $c$ such that $kP$ has a unimodular cover for every lattice $d$-polytope $P$ and every integer $k\ge c$.

The local version of this problem concerns cones. A cone is \emph{unimodular} if it is generated by a basis of $\Z^d$, whose elements we call its \emph{generators}, and a \emph{unimodular cover} of a cone $C$ is a finite family of unimodular cones whose union is $C$. A unimodular cover of $kP$ induces a unimodular cover of the \emph{corner cone} $\R_{\ge0}(P-v)$ at every vertex $v$ of $P$: the simplices containing $kv$ span unimodular cones with generators in $k(P-v)$. For cones, the dilation factor is thus replaced by a bound on the generators. For a rational pointed polyhedral cone $C\subseteq\R^d$ of dimension $d$, let $\Delta_C$ be the convex hull of $0$ and the primitive lattice generators of its extreme rays. Let $\ccone_d$ be the smallest positive integer $c$ such that every rational pointed $d$-cone $C$ has a unimodular cover with generators in $c\Delta_C$.

Unimodular covers of cones are also motivated by integer analogues of Carath\'eodory's theorem. The \emph{Hilbert basis} of a rational pointed $d$-cone $C$ is the unique minimal set of lattice vectors generating $C\cap\Z^d$ by nonnegative integer combinations. It consists of the nonzero lattice points of $C$ that are not sums of two nonzero lattice points of $C$. For $d\ge2$, Seb\H{o}~\cite{Sebo90} showed that every lattice point of $C$ is a nonnegative integer combination of at most $2d-2$ distinct Hilbert basis elements, improving the bound $2d-1$ of Cook, Fonlupt, and Schrijver~\cite{CookFonluptSchrijver86}. The \emph{integer Carath\'eodory conjecture} asserted that $d$ elements suffice, as in the conic form of Carath\'eodory's theorem. A unimodular cover using only Hilbert basis elements would imply the conjectured bound, since every lattice point in a unimodular cone is a nonnegative integer combination of its $d$ generators. Seb\H{o}~\cite{Sebo90} conjectured that such a cover always exists. Bruns and Gubeladze~\cite{BrunsGubeladze99} disproved this \emph{unimodular Hilbert cover conjecture} by exhibiting a six-dimensional cone without such a cover. Bruns, Gubeladze, Henk, Martin, and Weismantel~\cite{BrunsEtAl99} then showed that this cone even violates the integer Carath\'eodory conjecture: it has a lattice point requiring seven Hilbert basis elements. If generators outside the Hilbert basis are allowed, the question is how large they must be, and this is what $\ccone_d$ measures. A unimodular cover with generators in $c\Delta_C$ still expresses every lattice point of $C$ as a nonnegative integer combination of at most $d$ lattice points of $c\Delta_C$.

The covering thresholds $\cpol_d$ and $\ccone_d$ coincide in low dimensions. Both equal $1$ for $d=1,2$ and $2$ for $d=3$~\cite[Section~1]{BrunsGubeladze02}, \cite[Section~3.C]{BrunsGubeladze09}. The equality $\cpol_3=2$ is due to Kantor and Sarkaria~\cite{KantorSarkaria03} (see also~\cite[Corollary~4.2]{SantosZiegler13}), and $\ccone_3=2$ rests on Seb\H{o}'s unimodular Hilbert triangulations of three-dimensional cones~\cite{Sebo90}. In general, Bruns and Gubeladze~\cite[Theorems~1.1 and~1.3, Proposition~3.1]{BrunsGubeladze02} obtained upper bounds exponential in $d^{3/2}$ and proved that $\ccone_d\le\cpol_d\le\sqrt d\,(d+1)\,\ccone_d$. An improved cone-covering lemma of von Thaden led to the polynomial bounds~\cite[Theorems~2.2.9 and~2.2.11]{vonThaden07}
\begin{equation}\label{eq:KnownUpperBounds}
    \cpol_d=O\bigl(d^{5+\frac32\log_2 3}\bigr),\qquad
    \ccone_d=O\bigl(d^{\frac72+\frac32\log_2 3}\bigr),
\end{equation}
where the exponents are approximately $7.38$ and $5.88$.\footnote{The bounds $O(d^6)$ and $O(d^{2+\frac32\log_2 3})$ stated in~\cite[Theorems~3.23 and~3.24]{BrunsGubeladze09} lack the factor $\lceil\sqrt{d-1}\,\rceil(d-1)$.} For related bounds on triangulations of simplicial cones, see~\cite{BrunsvonThaden17,vonThaden21}. Both thresholds are at least $d-1$; see \cref{sec:LowerBounds}. Bruns and Gubeladze~\cite[Remark~1.4(e)]{BrunsGubeladze02} asked whether $\cpol_d=d-1$ for every $d\ge2$.

We show that both covering thresholds grow linearly in the dimension.

\begin{theorem}
    \label{thm:Main}
    For every $d\in\N$,
    \begin{equation*}
        d-1\le\ccone_d\le\cpol_d\le2d.
    \end{equation*}
\end{theorem}

In particular, every lattice point of a rational pointed $d$-cone $C$ is a nonnegative integer combination of the elements of some basis of $\Z^d$ contained in $2d\Delta_C$. The lower bound is attained for $d=2,3$, and it remains open whether $\ccone_d=d-1$ or even $\cpol_d=d-1$ for all $d\ge2$. A further open question, a variant of one raised by Seb\H{o}~\cite[p.~453]{Sebo90} and also posed by Henk and Weismantel, asks whether every simplicial cone $C$ has a unimodular cover whose generators lie in the parallelepiped spanned by the primitive lattice generators of the extreme rays of $C$. A positive answer would give $\ccone_d=d-1$ for all $d\ge2$. Such covers would exist if every lattice parallelepiped had a unimodular cover, a question raised by Codenotti and Santos~\cite[Question~1.5]{CodenottiSantos23}.

\paragraph{Proof strategy.}
\Cref{sec:LowerBounds} recalls the known lower bounds. For the upper bound, we reduce to covering dilations of the standard simplex with respect to lattices containing $\Z^d$. The proof uses the analogous statement for the nonnegative orthant, and both are proved by induction on $d$.

For cones (\cref{sec:Cones}), we drop a coordinate of maximum value, apply induction to the projected point, and lift the resulting basis. The lifted cone contains the point but may have generators with a negative last coordinate. Subdividing the cone eliminates them while preserving the height bound.

For polytopes (\cref{sec:Polytopes}), we distinguish points close to a vertex from the remaining points. Near a vertex, we use the cone bound and apply a staircase triangulation to the face of the cone spanned by generators of height less than $d$. Elsewhere, we project along an edge, cover the projection by induction, and choose a lift of the resulting simplex that minimizes the vertical gap below the point. Adding one vertex then gives the required simplex. Related ideas appear in~\cite[Lemma~5.1]{BrunsGubeladze02}, which projects along an extreme ray and lifts bases, and in~\cite[Section~2]{BrunsGubeladze02}, which uses partial-sum coordinates with ordered dilation factors. Neither of our arguments uses the multiplicities of simplicial cones, on which the proofs of~\eqref{eq:KnownUpperBounds} rely~\cite[Section~3.C]{BrunsGubeladze09}.

\paragraph{Notation.}
Write $\N=\{1,2,\dots\}$ and let $e_1,\dots,e_d$ denote the standard basis vectors of $\R^d$. We use $\cone$ and $\conv$ for conical and convex hulls, respectively. For the points $x$, $y$, $z$, subscripts denote coordinates, whereas indexed letters such as $u_i$, $v_i$, $w_i$ denote vectors. The \emph{height} of $x$ is $h(x)=x_1+\dots+x_d$, and the standard simplex is
\begin{equation*}
    \Delta_d=\conv(0,e_1,\dots,e_d)
    =\{x\in\Orth d:h(x)\le1\}.
\end{equation*}

A lattice is the integer span of linearly independent vectors. Relative to a lattice $\Lambda$, a cone is \emph{$\Lambda$-unimodular} if it is generated by a basis of $\Lambda$, whose elements are again called its generators, and a simplex is \emph{$\Lambda$-unimodular} if its vertices lie in $\Lambda$ and its edge vectors at one vertex form such a basis. For a lattice of lower rank, we work in its linear span. Invertible linear maps preserve unimodularity when applied to both the lattice and the cone or simplex. Translating a simplex by a lattice vector also preserves unimodularity. A bounded set contains only finitely many lattice points. Thus a common bound on the generators or vertices ensures that a pointwise construction yields a finite cover.

For $d\ge2$, let $\pr\colon\R^d\to\R^{d-1}$ forget the last coordinate. We write $x=(x',x_d)$, where $x'=\pr(x)$, and use $h$ for the coordinate sum in either dimension. For a lattice $\Lambda\supseteq\Z^d$, the projection $\pr(\Lambda)$ is a lattice because it contains $\Z^{d-1}$ with index at most $[\Lambda:\Z^d]<\infty$. Write $\Lambda\cap\R e_d=\Z\delta e_d$ with $\delta>0$. The spacing $\delta$ between consecutive lattice points in each nonempty vertical fiber is at most $1$ because $e_d\in\Lambda$.

\section{Lower bounds}
\label{sec:LowerBounds}

Both inequalities of the following lemma are known~\cite[Remark~1.4(f) and Proposition~3.1]{BrunsGubeladze02}; we include the short proofs for completeness. For the first, we use the cone over the simplex in~\cite[Examples~2.47 and~2.58]{BrunsGubeladze09}, a variant of an example of Ewald and Wessels~\cite{EwaldWessels91}.

\begin{lemma}
    \label{lem:LowerBounds}
    For every $d\in\N$, we have $d-1\le\ccone_d\le\cpol_d$.
\end{lemma}

\begin{proof}
    Every element of the Hilbert basis of a rational pointed cone $C$ occurs as a generator in every unimodular cover of $C$. Indeed, a Hilbert basis element is a nonnegative integer combination of the generators of any covering cone containing it. Since it cannot be written as a sum of two nonzero lattice points of $C$, it must itself be a generator.

    For the first inequality, it suffices to consider $d\ge3$. Set
    \begin{equation*}
        v=(1,\dots,1,d),\qquad
        C=\cone(e_1,\dots,e_{d-1},v),\qquad
        w=(1,\dots,1).
    \end{equation*}
    The point $w=(1-\frac1d)(e_1+\dots+e_{d-1})+\frac1d\,v$ lies in $C$, and we first show that it belongs to the Hilbert basis of $C$. In any decomposition of $w$ into lattice points of $C$, some summand $z$ has $z_d=1$. As $z\in C$, the coefficient of $v$ in $z$ is $z_d/d=1/d$, so $z_i\ge1/d$ for $i<d$, and hence $z_i\ge1$ by integrality. Thus $z\ge w$ coordinatewise. Since $C\subseteq\Orth d$, we must have $z=w$, and all other summands vanish. Hence $w$ is a Hilbert basis element and therefore a generator in every unimodular cover of $C$. On the other hand, the coefficients in the above representation of $w$, which is unique, sum to $d-2+2/d>d-2$. Hence $w\notin(d-2)\Delta_C$, and so $\ccone_d\ge d-1$.

    For the second inequality, let $C$ be a rational pointed $d$-cone and set $c=\cpol_d$, which is finite~\cite{BrunsGubeladze02}; see also \cref{sec:Polytopes}. Cover $c\Delta_C$ by unimodular simplices. Those containing $0$ cover a neighborhood of $0$ in $c\Delta_C$, since the finitely many remaining simplices have positive distance from $0$. As $C$ is pointed, $0$ is a vertex of $c\Delta_C$ and hence of each simplex containing it. The cones over these simplices therefore form a unimodular cover of $C$ with generators in $c\Delta_C$.
\end{proof}

\section{Unimodular covers of cones}
\label{sec:Cones}

For cones, \cref{lem:Cones} below gives slightly more than \cref{thm:Main}, namely $\ccone_d\le2d-1$. To see this, triangulate a rational pointed $d$-cone $C$ using only its extreme rays~\cite[Remark~1.2]{BrunsGubeladze02}. For each full-dimensional simplicial cone $C'$ in the triangulation, let $A$ be the linear map sending its primitive generators to $e_1,\dots,e_d$. Then $AC'=\Orth d$, $A\Delta_{C'}=\Delta_d$, and $\Lambda=A\Z^d$ contains $\Z^d$. By \cref{lem:Cones}, the orthant $\Orth d$ is covered by $\Lambda$-unimodular cones with generators in $(2d-1)\Delta_d$. Their preimages under $A$ are unimodular cones covering $C'$ with generators in $(2d-1)\Delta_{C'}\subseteq(2d-1)\Delta_C$. Doing this for every $C'$ gives the desired cover of $C$.

\begin{lemma}
    \label{lem:Cones}
    Let $d\in\N$ and let $\Lambda\supseteq\Z^d$ be a lattice. Every point of $\Orth d$ lies in a $\Lambda$-unimodular cone contained in $\Orth d$ whose generators have height at most $2d-1$.
\end{lemma}

\begin{proof}
    We induct on $d$. For $d=1$, the positive generator of $\Lambda$ is at most $1$. Suppose $d\ge2$. Since the origin lies in every cone, it suffices to consider a point $0\ne x\in\Orth d$. After permuting coordinates, we may assume that $x_d=\max_i x_i$. Thus $x_d\ge m(x)$, where $m(z)=h(z')/(d-1)$ denotes the mean of the first $d-1$ coordinates of $z$. \cref{fig:Cones} illustrates the rest of the argument for $d=2$.

    \begin{figure}[ht]
        \centering
        \begin{tikzpicture}[x=1.25cm,y=1.25cm,font=\small,>={Stealth[length=4.5pt,width=3.6pt]},
            lat/.style={circle,fill=black!38,inner sep=0pt,minimum size=2.4pt},
            inB/.style={circle,fill=black,inner sep=0pt,minimum size=3.2pt},
            pt/.style={circle,draw=black,fill=white,line width=0.7pt,inner sep=0pt,minimum size=3.6pt},
            vec/.style={->,line width=0.9pt},
            ray/.style={line width=0.4pt},
            axis/.style={->,line width=0.4pt,black!65},
            lab/.style={inner sep=1.5pt,fill=white}]
            % (a) the lifted cone
            \begin{scope}
                \begin{scope}
                    \clip (-0.3,-1.15) rectangle (2.35,1.75);
                    \fill[black!10] (0,0) -- (3,-3) -- (3,3) -- (0,3) -- cycle;
                    \draw[ray] (0,0) -- (3,-3);
                \end{scope}
                \draw[axis] (-0.3,0) -- (2.55,0) node[right,inner sep=2pt] {$x_1$};
                \draw[axis] (0,-1.15) -- (0,1.95) node[above,inner sep=2pt] {$x_2$};
                \foreach \i in {1,2} \node[below,inner sep=3pt,font=\scriptsize,black!65] at (\i,0) {$\i$};
                \foreach \i in {0,1,2} \foreach \j in {-1,0,1} \node[lat] at (\i,\j) {};
                \foreach \i in {0.5,1.5} \foreach \j in {-0.5,0.5,1.5} \node[lat] at (\i,\j) {};
                \draw[densely dotted,line width=0.5pt] (0.5,0) -- (0.5,-0.5);
                \draw[line width=0.6pt] (0.5,-0.06) -- (0.5,0.06) node[above,inner sep=2pt] {$v_1$};
                \draw[vec] (0,0) -- (0.5,-0.5);
                \node at (0.5,-0.78) {$w_1$};
                \draw[vec] (0,0) -- (0,1) node[left,inner sep=3pt] {$\delta e_2$};
                \node[pt,label={[inner sep=2pt]right:$x$}] at (0.85,1.4) {};
                \node at (2.08,1.52) {(a)};
            \end{scope}
            % (b) the subdivision step
            \begin{scope}[xshift=6cm]
                \begin{scope}
                    \clip (-0.3,-1.15) rectangle (2.35,1.75);
                    \fill[black!10] (0,0) -- (3,3) -- (0,3) -- cycle;
                    \begin{scope}
                        \clip (0,-1) -- (2,1) -- (0,1) -- cycle;
                        \foreach \c in {-3,-2.87,...,1.05} \draw[black!40,line width=0.25pt] (0,\c) -- (3,\c+3);
                    \end{scope}
                    \draw[densely dashed,line width=0.5pt] (0,-1) -- (2,1) -- (0,1);
                    \draw[ray] (0,0) -- (3,-3);
                    \draw[ray] (0,0) -- (3,3);
                \end{scope}
                \draw[axis] (-0.3,0) -- (2.55,0) node[right,inner sep=2pt] {$x_1$};
                \draw[axis] (0,-1.15) -- (0,1.95) node[above,inner sep=2pt] {$x_2$};
                \foreach \i in {1,2} \node[below,inner sep=3pt,font=\scriptsize,black!65] at (\i,0) {$\i$};
                \foreach \p in {(1,-1),(2,-1),(2,0),(1.5,-0.5),(0.5,1.5),(1.5,1.5)} \node[lat] at \p {};
                \foreach \p in {(0,-1),(0,0),(0,1),(0.5,-0.5),(0.5,0.5),(1,0),(1,1),(1.5,0.5),(2,1)} \node[inB] at \p {};
                \draw[densely dotted,line width=0.5pt] (0,1) -- (0.5,0.5) -- (0.5,-0.5);
                \draw[vec] (0,0) -- (0.5,-0.5);
                \node at (0.5,-0.78) {$z$};
                \draw[vec] (0,0) -- (0,1) node[left,inner sep=3pt] {$y$};
                \draw[vec] (0,0) -- (0.5,0.5);
                \node[lab,anchor=west] at (0.62,0.36) {$y+z$};
                \node[lab] at (1.5,0.76) {$B$};
                \node[pt,label={[inner sep=2pt]right:$x$}] at (0.85,1.4) {};
                \node at (2.08,1.52) {(b)};
            \end{scope}
        \end{tikzpicture}
        \caption{The proof of \cref{lem:Cones} for $d=2$ and $\Lambda=\Z^2+\Z(\frac12,\frac12)$, where $\delta=1$ and $m(z)=z_1$. (a)~The shaded cone generated by $\delta e_2$ and the lift $w_1=(\frac12,-\frac12)$ of $v_1=\frac12$ contains $x$ but is not contained in $\Orth2$. (b)~The lattice points in the hatched triangle form $B$. Subdividing along the ray through $y+z$, where $y=\delta e_2$ and $z=w_1$, gives the shaded $\Lambda$-unimodular cone in $\Orth2$ containing $x$.}
        \label{fig:Cones}
    \end{figure}
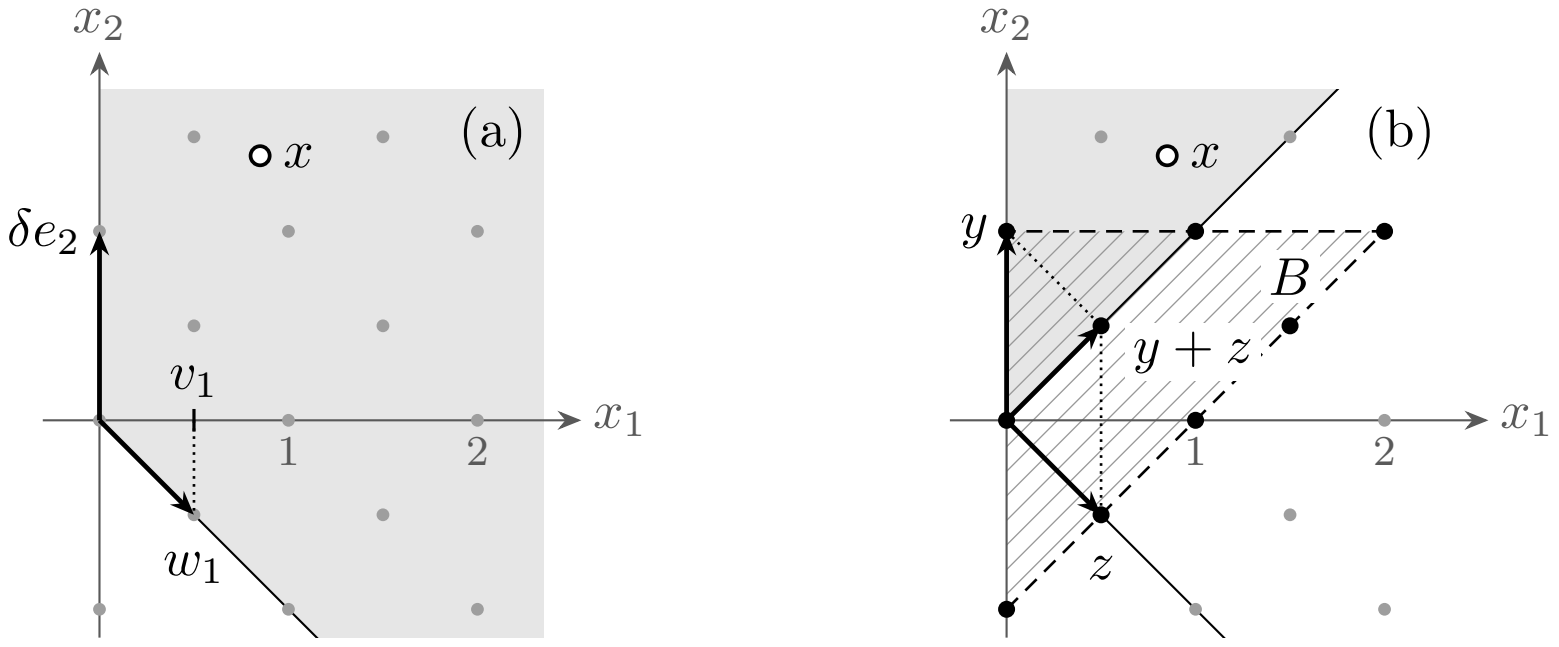

    By induction, $\pr(\Lambda)$ has a basis $v_1,\dots,v_{d-1}$ in $\Orth{d-1}$ such that $h(v_i)\le2d-3$ and $x'=\sum_i\lambda_i v_i$ for some $\lambda_i\ge0$. Since $\delta\le1$, we can lift each $v_i$ to $w_i=(v_i,t_i)\in\Lambda$ with
    \begin{equation*}
        m(w_i)-1\le t_i<m(w_i)=\frac{h(v_i)}{d-1}<2.
    \end{equation*}
    Hence $h(w_i)<2d-1$. Together with $\delta e_d$, which generates the kernel of $\pr$ on $\Lambda$, the lifts form a basis of $\Lambda$. The resulting cone contains $x$ since $\sum_i\lambda_i t_i\le\sum_i\lambda_i m(w_i)=m(x)\le x_d$. However, some $t_i$ may be negative, so this cone need not lie in $\Orth d$.

    To remove negative last coordinates, let
    \begin{equation*}
        B=\{z\in\Lambda:z'\in\Orth{d-1},\ m(z)-1\le z_d\le1\}.
    \end{equation*}
    For $z\in B$, we have $0\le m(z)\le2$ and $-1\le z_d\le1$, so $B$ is finite and $h(z)\le2(d-1)+1=2d-1$. Since $\delta e_d\in B$, the cone constructed above has its generators in the finite set $B\cup\{w_1,\dots,w_{d-1}\}$. We may therefore choose an inclusion-minimal $\Lambda$-unimodular cone containing $x$ with generators in this set.

    Suppose some generator $z$ has $z_d<0$. Since $x\ne0$ is a nonnegative combination of the generators and $x_d\ge m(x)$, some generator $y$ satisfies $y_d\ge m(y)$. Then $y\ne z$ because $z_d<0\le m(z)$. Each lift satisfies $t_i<m(w_i)$, so $y$ is not a lift and hence $y\in B$. As $z_d\ge m(z)-1$ holds for the elements of $B$ and for the lifts alike, we obtain
    \begin{equation*}
        m(y+z)-1\le y_d+z_d<y_d\le1.
    \end{equation*}
    Thus $y+z\in B$. Subdividing along the ray through $y+z$ gives two proper $\Lambda$-unimodular subcones, obtained by replacing $y$ or $z$ by $y+z$. At least one contains $x$, contradicting minimality. Hence every generator of the chosen cone has a nonnegative last coordinate. The cone therefore lies in $\Orth d$, and its generators have height at most $2d-1$.
\end{proof}

\section{Unimodular covers of multiples of polytopes}
\label{sec:Polytopes}

To prove $\cpol_d\le2d$, fix an integer $k\ge2d$ and triangulate a lattice $d$-polytope $P$ into lattice simplices. For each $d$-simplex $Q=\conv(q_0,\dots,q_d)$ in the triangulation, let $A$ be the linear map with $A(q_i-q_0)=e_i$ for $1\le i\le d$. The affine map $x\mapsto A(x-kq_0)$ sends $kQ$ to $k\Delta_d$ and, since $kq_0\in\Z^d$, sends $\Z^d$ to $\Lambda=A\Z^d\supseteq\Z^d$. Thus the covers given by \cref{lem:Polytopes} pull back to unimodular covers of the simplices $kQ$, which together cover $kP$.

\begin{lemma}
    \label{lem:Polytopes}
    Let $d\in\N$, let $\Lambda\supseteq\Z^d$ be a lattice, and let $k\ge2d$ be an integer. Every point of $k\Delta_d$ lies in a $\Lambda$-unimodular simplex contained in $k\Delta_d$.
\end{lemma}

\begin{proof}
    We induct on $d$. For $d=1$, the intervals between consecutive lattice points cover $[0,k]$. Now let $d\ge2$. Fix $x\in k\Delta_d$ and set $x_0=k-h(x)$. Permuting the scaled barycentric coordinates $x_0,\dots,x_d$ induces an affine unimodular map of $k\Delta_d$ that sends $\Lambda$ to a lattice containing $\Z^d$. We may therefore assume $x_0\ge x_d\ge x_i$ for $1\le i<d$.

    \emph{Case 1: $x_d<1$.} Then $h(x)\le d x_d<d$. By \cref{lem:Cones}, $x$ lies in a $\Lambda$-unimodular cone in $\Orth d$ with generators $u_i$ ordered by height $a_i=h(u_i)$ so that $a_1\le\dots\le a_d\le2d-1$.

    Truncating this cone at height $h(x)$ gives the convex hull of $0$ and the points $p_i=h(x)u_i/a_i$, which contains $x$. Let $r$ be the number of indices with $a_i<d$. For $i>r$, we have $p_i\in[0,u_i]$, so
    \begin{equation*}
        x\in\conv(y,u_{r+1},\dots,u_d)
        \qquad\text{for some } y\in\conv(0,p_1,\dots,p_r).
    \end{equation*}
    In particular, $h(y)\le h(x)<d$. If $r=0$, then $x$ lies in the $\Lambda$-unimodular simplex $\conv(0,u_1,\dots,u_d)$, which is contained in $k\Delta_d$ because $a_d\le2d-1<k$. Assume $r\ge1$. We shall find an $r$-simplex $S$ in the face $\cone(u_1,\dots,u_r)$ that contains $y$, is unimodular with respect to the lattice $\sum_{i\le r}\Z u_i$, and satisfies $h<2d$ on $S$. Together with $u_{r+1},\dots,u_d$, its vertices will span the required simplex.

    On the face $\cone(u_1,\dots,u_r)$, write $z=\sum_{i=1}^r t_i u_i$ and set $s_i=t_i+\dots+t_r$. The coordinates $s_1,\dots,s_r$ identify the face with $\{s_1\ge\dots\ge s_r\ge0\}$ and the lattice $\sum_{i\le r}\Z u_i$ with $\Z^r$. Setting $a_0=0$, we obtain
    \begin{equation*}
        h(z)=\sum_{i=1}^r(a_i-a_{i-1})s_i,
    \end{equation*}
    where the coefficients are nonnegative because the generators are ordered by height.

    Triangulate each unit cube $n+[0,1]^r$, $n\in\Z^r$, by ordering the coordinates of $s-n$. The simplices of this staircase triangulation of $\R^r$ are the closures of the regions into which the hyperplanes $s_i=\ell$ and $s_i-s_j=\ell$, $\ell\in\Z$, dissect $\R^r$~\cite[Proposition~3.1]{BrunsGubeladze09}. They are unimodular since successive vertices differ by distinct standard basis vectors. Since $s_i=s_{i+1}$ and $s_r=0$ are among these hyperplanes, the face $\{s_1\ge\dots\ge s_r\ge0\}$ is a union of simplices of the triangulation.

    Choose an $r$-simplex $S$ containing $y$ in the induced triangulation of the face. Each $s_i$ varies by at most $1$ on $S$, so $h$ varies by at most $\sum_{i=1}^r(a_i-a_{i-1})=a_r<d$. Since $h(y)<d$, we get $h<2d$ on $S$.

    Adjoining $u_{r+1},\dots,u_d$ to $S$ gives a simplex in $k\Delta_d$ containing $x$. Indeed, it is contained in $\Orth d$, and $h<2d\le k$ at its vertices because $a_i\le2d-1$ for $i>r$. The edge vectors of $S$ at a vertex $b$ form a basis of $\sum_{i\le r}\Z u_i$, and the vectors $u_i-b$ for $i>r$ complete it to a basis of $\Lambda$, so this simplex is $\Lambda$-unimodular.

    \emph{Case 2: $x_d\ge1$.} Then $x_0\ge x_d\ge1$ and $h(x')=k-x_0-x_d\le k-2$. Since $k-2\ge2(d-1)$, induction gives a $\pr(\Lambda)$-unimodular simplex $\conv(v_1,\dots,v_d)\subseteq(k-2)\Delta_{d-1}$ containing $x'$. Write $x'=\sum_i\alpha_i v_i$ with $\alpha_i\ge0$ and $\sum_i\alpha_i=1$.

    For any choice of lifts $w_i\in\Lambda$ of the $v_i$, the point $\sum_i\alpha_i w_i$ projects to $x'$, so $x=\sum_i\alpha_i w_i+t\delta e_d$ for some $t\in\R$. Among all choices with $w_i\in k\Delta_d$ and $t\ge0$, take one for which $t$ is minimal. There are finitely many such choices, and lifts with last coordinates in $[0,\delta)$ are among them since $h(v_i)\le k-2$ and $\delta\le1\le x_d$.

    Since $\sum_i\alpha_i h(w_i)\le h(x)=k-x_0\le k-1$, some $j$ with $\alpha_j>0$ satisfies $h(w_j)\le k-1$. Thus $w_j+\delta e_d\in k\Delta_d$. Minimality gives $t<\alpha_j$, since otherwise replacing $w_j$ by $w_j+\delta e_d$ would decrease $t$ by $\alpha_j$ while keeping it nonnegative. Hence
    \begin{equation*}
        x=\sum_{i\ne j}\alpha_i w_i+(\alpha_j-t)w_j+t(w_j+\delta e_d).
    \end{equation*}
    This is a convex combination of the vertices of a $\Lambda$-unimodular simplex in $k\Delta_d$. Indeed, the edge vectors $w_i-w_j$ for $i\ne j$ project to a basis of $\pr(\Lambda)$, and $\delta e_d$ generates the kernel of $\pr$ on $\Lambda$.
\end{proof}

\begin{proof}[Proof of \cref{thm:Main}]
    Together with the reduction at the beginning of this section, \cref{lem:Polytopes} gives $\cpol_d\le2d$. The remaining inequalities follow from \cref{lem:LowerBounds}.
\end{proof}

The proofs of \cref{lem:Cones,lem:Polytopes} are constructive: for a given point, they recursively produce a unimodular cone or simplex containing it. The minimality arguments can be replaced by iterating the subdivision step in the first proof and by raising one lift at a time in the second; both iterations terminate after finitely many steps.

\section*{Acknowledgments}
The authors thank Joseph Paat for inspiring discussions. OpenAI's GPT-6.2 Astra and Anthropic's Claude Fable 5.2 were used to help prepare the manuscript.

\newcommand{\etalchar}[1]{$^{#1}$}

\end{document}